\documentclass[11pt]{amsart}
\usepackage{geometry}
\usepackage{amsmath}
\usepackage{graphicx}
\usepackage[colorlinks=true, allcolors=blue]{hyperref}
\usepackage{amsfonts}
\usepackage{amssymb}
\usepackage{amsthm}
\usepackage{MnSymbol}
\usepackage{mathrsfs}
\usepackage[utf8]{inputenc}
\usepackage{MnSymbol}
\usepackage{bbding}
\usepackage{tikz}
\usepackage{setspace}
\usepackage{comment}
\usepackage{physics}
\usepackage{subcaption}
\usepackage{chngcntr}
\usepackage[
backend=biber,
style=alphabetic,
sorting=nyt,
maxbibnames=7
]{biblatex}
\DeclareFieldFormat[article]{title}{#1}
\DeclareFieldFormat[thesis]{title}{#1}
\DeclareFieldFormat[inproceedings]{title}{#1}
\renewbibmacro{in:}{}
\newtheorem{theorem}{Theorem}
\numberwithin{theorem}{section}
\newtheorem{lemma}[theorem]{Lemma}
\newtheorem{proposition}[theorem]{Proposition}

\counterwithout{figure}{section}
\counterwithout{figure}{subsection}

\newtheorem{conjecture}[theorem]{Conjecture}
\newtheorem{corollary}[theorem]{Corollary}

\theoremstyle{definition}
\newtheorem{definition}[theorem]{Definition}

\theoremstyle{remark}

\newcommand{\N}{\mathbb{N}}

\newcommand{\C}{\mathbb{C}}
\newcommand{\R}{\mathbb{R}}

\newcommand{\Rexn}{\overline{\mathbb{R}^n}}
\newcommand{\Cant}{\mathcal{C}}

\newcommand{\Mdim}[1]{%
\textup{Mdim}(#1)%
}
\newcommand{\UMdim}[1]{%
\overline{\textup{Mdim}}(#1)%
}
\newcommand{\LMdim}[1]{%
\underline{\textup{Mdim}}(#1)%
}
\newcommand{\Pdim}[1]{%
\textup{Pdim}(#1)%
}

\newcommand{\diam}[1]{%
\textup{diam}(#1)%
}

\newcommand{\card}[1]{%
\textup{card}(#1)%
}

\newcommand{\dist}[1]{%
\textup{dist}(#1)%
}

\newcommand{\Bra}[1]{%
\mathcal{B}(#1)%
}
\newcommand{\pobra}[1]{%
\mathcal{P}(#1)%
}

\begin{document}

\title[Uniformly quasiregular maps]{Dimensions of Julia sets of uniformly quasiregular maps}
\author{Daniel A. Nicks and Peter Rose}

\address{%
School of Mathematical Sciences\\
The University of Nottingham\\
Nottingham\\
NG7 2RD\\
United Kingdom
}
\email{dan.nicks@nottingham.ac.uk}

\address{%
School of Mathematical Sciences\\
The University of Nottingham\\
Nottingham\\
NG7 2RD\\
United Kingdom
}
\email{peter.rose1@nottingham.ac.uk}

\begin{abstract}
We show that for all values $h,p \in \mathbb{R}$, where $0<h\le p<n$ and $n\ge2$, there exists a hyperbolic uniformly quasiregular map $f:\mathbb{R}^n \to \mathbb{R}^n$ such that the Hausdorff dimension of the Julia set $J(f)$ is equal to $h$, and the packing dimension of $J(f)$ is equal to $p$. Using similar techniques we prove that for all $\epsilon >0$, there exists an open set $U$ and a hyperbolic uniformly quasiregular map $f:\mathbb{R}^n \to \mathbb{R}^n$, where $U\cap J(f) \neq \emptyset$, and the difference between the Hausdorff dimension of $J(f)$ and $U \cap J(f)$ is strictly greater than $n - \epsilon$. In other words, we show that the difference between the dimension of a small subset of the Julia set and the dimension of the whole Julia set can be as large as desired. 
\end{abstract} 
\maketitle

\vspace{-4mm}
\section{Introduction}
The iteration theory of quasiregular mappings has emerged as a vibrant area of research over the last thirty years. Informally speaking, these maps send infinitesimal spheres to infinitesimal ellipsoids of bounded eccentricity. For a formal definition, see Section ~\ref{sec:prelims}. Quasiregular mappings are a natural class of mappings to which ideas from holomorphic dynamics may be generalised. Fundamental theorems from complex analysis, such as Montel's theorem and Picard's theorem, have analogues for the class of quasiregular maps, see \cite{quasi_montel, quasi_picard}. In particular, the dynamical theory of the subclass of uniformly quasiregular mappings has seen great interest. We say that a quasiregular map $f:\Rexn \to \Rexn$ is \textit{uniformly} quasiregular (uqr) if there exists some uniform bound $K'\ge 1$ where for all $m \in \N$, the iterate $f^m$ is $K'-$quasiregular. In other words, these are the mappings where the dilatation does not become arbitrarily large under iteration. 

Formally, given a uniformly quasiregular self-map $f$ of the $n-$sphere $\R^n \cup \{\infty \}=\Rexn$ equipped with the spherical metric, we define the Julia set $J(f)$ as the set of points $x \in \Rexn$ where there does not exist a neighbourhood of $x$ on which the family of iterates $\{f^m: m\in \N\}$ is normal. Iwaniec and Martin \cite{qr_semigroups} gave the first examples of uniformly quasiregular maps of the $n-$sphere whose Julia sets are Cantor sets. Mayer  \cite{lattes_uqr} gave examples of uniformly quasiregular maps which are analogues of power maps and Latt\`{e}s maps. These examples have been around for some time. However, recently a new example from Fletcher and Martin \cite{cantor_onion} shows that a uniformly quasiregular map of $\overline{\R^3}$ may have infinitely many Fatou components. Also, in \cite{nicks_cantor_sets} new examples of uniformly quasiregular maps of $\R^n$ with Cantor Julia sets have been developed.

In this paper, we confine our attention to uniformly quasiregular maps of polynomial type. We say a uniformly quasiregular map $f:\R^n \to \R^n$ is of \textit{polynomial type} if $|f(x)| \to \infty$ as $|x| \to \infty$. This is equivalent to the map $f$ having finite degree, see \cite{poly_type_finite_degree}. For these maps we have an equivalent definition of the Julia set. Let the \textit{escaping set} of $f$ be the set of points \[I(f) = \{x \in \R^n: |f^m(x)| \to \infty, \text{ as } m \to \infty\}.\] Then 
\begin{equation*}
J(f) = \partial I(f).
\end{equation*}
Note that one can define the Julia set of complex polynomials in the same manner.

We say $F \subset \R^n$ is a \textit{Cantor set} if it is homeomorphic to the standard middle-third Cantor set, which we denote as $\Cant$. In this paper we will be focussed on Julia sets which are Cantor sets. We may refer to these as Cantor Julia sets. Such Julia sets have been the subject of a great deal of research in quasiregular dynamics, see for example \cite{julia_sets_wild, gen2_cantor_sets, Fletcher_Stoertz_Vellis_2025}. Moreover, Martin and Peltonen \cite{stoilow_higher_dims} showed that for a general quasiregular map $f:\Rexn \to \Rexn$ there exists a quasiconformal map $h$ and uniformly quasiregular map $g$ such that $f = g \circ h$, and $g$ has a Julia set which is a Cantor set. This in particular highlights the significance of uniformly quasiregular mappings with Cantor Julia sets. It is known that for a uniformly quasiregular map of polynomial type, with Cantor Julia set, the set of repelling periodic points is dense in the Julia set \cite{spiders_webs_doughnuts}. It remains open whether this is always true more generally. 

Quasiregular maps are only locally H\"{o}lder continuous and therefore have a greater scope for exhibiting `wilder' fractal geometry in their Julia sets, compared with holomorphic maps. In this paper, we investigate what possible Hausdorff and packing dimensions can be exhibited by Cantor Julia sets. See Section \ref{sec:prelims} for the relevant definitions. Throughout we will denote the Hausdorff dimension of a set $X$ by $\dim(X)$ and the packing dimension by $\Pdim{X}$.  

The relationship between these dimensions is subtle. For many famous fractals, such as the middle-third Cantor set and the Sierpinski triangle, these notions of dimension coincide. Moreover, this is relatively easy to verify. On the other hand, there are many examples of sets for which they are known to differ. McMullen \cite{McMullen} and Bedford \cite{Bedford} gave an example of a class of sets for which these dimensions take on distinct values. These Bedford-McMullen carpets are attractors of iterated function systems comprising of affine maps. The difference between these values of dimension reveals something intrinsic to the geometry of the fractal. 

For transcendental entire functions, examples of Julia sets with these dimensions differing are known. Stallard \cite{Stallard} proved that for every $s \in (1,2]$ there exists a transcendental entire function $f$ with $\dim(J(f))=s$ and $\Pdim{J(f)} = 2$. Moreover, the investigation into the possible combinations of Hausdorff and packing dimension continued in papers by Bishop \cite{bishop_dim1} and Burkart \cite{burkart}. Bishop proved that the Julia set of a transcendental entire map could have Hausdorff dimension $1$. This, in combination with Stallard's results, shows all possible values of Hausdorff dimension are achieved. Burkart gave the first examples of Julia sets of transcendental entire maps with non-integer packing dimension. 

On the other hand, the situation for rational maps is quite different. As far as the authors are aware, there is no example of a rational map with a Julia set of differing Hausdorff and packing dimension. This question, in the case of complex polynomials, was mentioned in a talk by Christopher Bishop \cite{bishop_talk}. Moreover, Julia sets of hyperbolic rational maps are known to have equal Hausdorff and packing dimension \cite{Sullivan}. We say a rational map is \textit{hyperbolic} if the closure of the set of post-critical points is disjoint from the Julia set. 
 
\subsection{Statement of results}
We introduce a couple of terms now so that we may state the main result of this paper. Let $f:\R^n \to \R^n$ be a uniformly quasiregular map of polynomial type. The \textit{branch set} $\Bra{f}$ is the set of points $x \in \R^n$ where $f$ is not locally injective. For holomorphic maps, the branch set coincides with the set of critical points i.e points in $\C$ where the complex derivative is $0$. In general, however, a quasiregular map is only differentiable almost everywhere. 

We now define the quasiregular equivalent of the post-critical set. We call \[\pobra{f} = \overline{\bigcup_{m\ge 0}f^m(\Bra{f})}\] the \textit{post-branch set} of $f$. Analogous to the terminology for rational dynamics, we say that a uniformly quasiregular map of polynomial type is \textit{hyperbolic} if $\pobra{f} \cap J(f) = \emptyset$. We remark that a uniformly $1-$quasiregular map of polynomial type in the plane is in fact a polynomial of one complex variable. 

We are now in a position to state the main theorem. This result demonstrates that it is possible to realise sets with completely prescribed Hausdorff and packing dimension as Julia sets of hyperbolic uniformly quasiregular mappings. 

\begin{theorem} \label{theo:main_theorem}
Let $h,p \in \R$ be such that $0< h \le p < n$, where $n\ge 2$. Then there exists a hyperbolic uniformly quasiregular map $f:\R^n \to \R^n$ of polynomial type such that $\dim (J(f)) = h$ and $\Pdim{J(f)} = p$. 
\end{theorem}

We remark that all Julia sets produced in our theorem are Cantor sets. In addition, they are both uniformly perfect and uniformly disconnected. See Section \ref{sec:prelims} for the definitions. This, in fact, has to be the case because of the following more general results on uniformly quasiregular self maps of $\Rexn$. In \cite{FletcherNicks}, it was proved that Julia sets of these mappings are uniformly perfect. Then, in \cite{FletcherVellis}, Fletcher and Vellis proved that if the map is also hyperbolic, with a totally disconnected Julia set, then the Julia set must be uniformly disconnected. Therefore, it follows that if $f:\R^n \to \R^n$ is a hyperbolic uniformly quasiregular map with a totally disconnected Julia set, $J(f)$, then we have the following inequalities 
\begin{equation}\label{eq:dim_ineq}
0 < \dim (J(f)) \le \Pdim{J(f)} < n.
\end{equation}

From left to right, the first inequality comes from the fact that uniformly perfect sets cannot have Hausdorff dimension $0$, see for example \cite{Heinonen}. The second is true in general. Finally, the last inequality follows from the fact that uniformly disconnected subsets of $\R^n$ are porous in $\R^n$, implying that the packing dimension cannot be maximal, see for example \cite{porosity_packing}. In view of this, Theorem \ref{theo:main_theorem} is best possible for totally disconnected Julia sets. 

In addition, we note that in order for both the first and last inequalities in \eqref{eq:dim_ineq} to be strict, we cannot relax the hyperbolicity condition nor the uniformity of quasiregularity. In particular, it was shown by Bergweiler, in \cite{Bergweiler}, that for all $K \in (1,2)$, there exists a non-uniformly $K-$quasiregular map of polynomial type $p: \R^2 \to \R^2$, where $\deg (p) =2$ and \[\dim(J(p)) = 0.\] For more details on the iteration theory of non-uniformly quasiregular maps, see \cite{berg_surv_quasi, berg_fat_ju}. Moreover, Fei Yang \cite{FeiYang} produced examples of non-hyperbolic complex cubic polynomials with totally disconnected Julia sets of Hausdorff dimension $2$. 

Next, we prove a result which can be seen as a corollary of the construction used to establish Theorem \ref{theo:main_theorem}. The theorem illustrates the possible disparity between the values $\dim(U\cap J(f))$ and $\dim(J(f))$, where $U$ is an open set intersecting the Julia set. To distinguish between the two using fewer words, we sometimes employ the terminology `local' dimension and `global' dimension. The result is the following: 

\begin{theorem} \label{cor:large_small_local_dim}
Let $n\ge 2$. For any $0<\epsilon<n$ there exists a hyperbolic uniformly quasiregular map $f:\R^n \to \R^n$ of polynomial type and an open set $U$, where $U \cap J(f) \neq \emptyset$, such that $\dim(U \cap J(f)) < \epsilon$ and $\dim(J(f)) > n- \epsilon$.
\end{theorem}
We remark that the above result is also true for packing dimension. Moreover, it is well-known that for rational maps the local dimension and global dimension always coincide. 

Intuitively, if the $\epsilon$ in the above result is very small, then one is led to think that the dilatation of the mapping $f$ must be large. We make this intuition concrete by proving a general inequality which bounds the difference between the local dimension and global dimension of the Julia set. This bound depends only on the dilatation of the map and the dimension of the space $n$. 

\begin{theorem}\label{lower_bound_local_dimension}
Let $f: \Rexn \to \Rexn$ be a uniformly $K-$quasiregular map, where $n\ge 2$. Then for any open set $U$ intersecting the Julia set of $f$ we have that \[\dim (J(f)) \le  \dim(U \cap J(f)) \cdot K^{\frac{1}{n-1}}.\]
\end{theorem}

\subsection{Structure of the paper}
Section \ref{sec:prelims} contains all of the basic definitions regarding quasiregular mappings, dynamics, fractal dimensions etc. In Section \ref{sec:standard_cantor_set} we prove Theorem ~\ref{theo:main_theorem}. Then, in Section \ref{sec:local_dim}, we prove Theorem \ref{cor:large_small_local_dim} and Theorem \ref{lower_bound_local_dimension}. Finally, Section \ref{sec:uni_perf_and_uni_dis} includes direct proofs of the uniform perfectness and uniform disconnectedness of Cantor sets used in this work. We also discuss an important Cantor set uniformisation result by Vellis \cite{Vellis}.

\subsection{AI Declaration}
Generative AI has not been used in this work.

\section{Preliminaries} \label{sec:prelims}
\subsection{Notation}
Throughout this paper we write $f^k$ to denote the $k-$th iterate of the function $f$. When discussing solely functions of the plane, we use the notation $\C$ and $\R^2$ interchangeably. 

\subsection{Fractal Dimensions} \label{sec:dimension_defs}
Here we will introduce the definitions of the three types of dimension which are used in this paper. Firstly, we introduce a notion of dimension called Minkowski or box dimension, or box-counting dimension. It is one of the most amenable definitions to direct calculation. 

\begin{definition} 
Let $A \subset \R^n$ be a bounded set. Let $\mathcal{N}_\delta (A)$ be the minimum number of balls of radius $\delta$ needed to cover $A$. The upper-Minkowski dimension, which we denote $\UMdim{A}$, is defined as \[\UMdim{A} = \limsup_{\delta \to 0}\frac{\log(\mathcal{N}_\delta (A))}{-\log(\delta)}.\]

\noindent Analogously, we define the lower-Minkowski dimension: \[\LMdim{A} = \liminf_{\delta \to 0}\frac{\log(\mathcal{N}_\delta (A))}{-\log(\delta)}.\] 

\noindent If $\UMdim{A} = \LMdim{A}$ then we say that the Minkowski dimension, $\Mdim{A}$, exists and equals the common value of $\UMdim{A}$ and $\LMdim{A}$.
\end{definition}
\begin{definition}[Hausdorff Dimension]
Let $X\subset \R^n$, and let $s\in [0,\infty)$. Let \[H_{\delta}^s(X) = \inf \left\{\sum_i \diam{X_i}^s: X\subset \bigcup_i X_i, \: \diam{X_i}\le \delta\right\},\] where $\diam{X} = \sup_{x,y\in X} |y-x|$ and the infimum is taken over all countable covers of $X$. 

If $0<\delta \le \delta'$, then $H^s_{\delta'}(X)\le H^s_{\delta}(X)$.  Hence, taking $\delta \to 0$ we obtain \[H^s(X) = \lim _{\delta \to 0} H^s_{\delta}(X),\] the $s-$dimensional Hausdorff measure, an outer measure on $\R^n$. Finally, there exists a unique value $\dim(X) \in [0,\infty)$ where \[\dim(X) = \inf\{s:H^s(X)=0\}= \sup\{s:H^s(X)=\infty\},\] called the Hausdorff dimension of $X$. 

\end{definition}
\begin{definition}[Packing Dimension]
Let $X\subset \R^n$ and let $s\in [0,\infty)$. Let  \[P^s_{\delta} (X) = \sup \left\{\sum_i \diam{B_i}^s \right\}\] where $ \delta > 0$ and the supremum is taken over all countable collections $\{B_i\}$ of pairwise disjoint, closed balls of radius less than $\delta$. If $0<\delta \le \delta'$ then $P^s_{\delta}(X)\le P^s_{\delta'}(X)$.  Hence, taking $\delta \to 0$ we obtain \[P^s_0(X) = \lim _{\delta \to 0} P^s_{\delta}(X).\] This does not yet define an outer measure. For example, if we take the set \\$X=\{0,1,1/2,1/3,1/4,\dots\}$, then $P_0^{1/2}(X)\ge 1$, breaking countable sub-additivity. 

To resolve this let \[P^s(X) = \inf \left\{\sum_i P^s_0 (X_i): X\subset \bigcup_i X_i\right\}\] where this infimum is over all countable covers. Now, $P^s(X)$ is an outer measure on $\R^n$. From the measure we obtain a value called the packing dimension of $X$, denoted $\Pdim{X}\in [0,\infty)$ where \[\Pdim{X} = \inf \{s:P^s(X)= 0\} = \sup \{s:P^s(X) = \infty\}. \] For more detailed introductions to these concepts, see for example \cite{Falconer} and \cite{Edgar}.
\end{definition}

Given a bounded set $X$ we have the following relationship between all three dimensions:  \[\dim(X) \le \Pdim{X} \le \UMdim{X}.\]

\subsection{Quasiregular Maps}
Here we introduce the definition of quasiregular maps and quasiconformal maps. 

\begin{definition}[Absolutely Continuous on Lines]
Let $D\subset \R^n$ be open and $n \ge2$. We define $ACL(D)$ as the set of continuous functions $f:D \to \R^n$ which are absolutely continuous on almost every line parallel to the coordinate axes. This implies that the partial derivatives of $f$ exist almost everywhere. 

We define the subset $ACL^n(D)$ to be the set containing all $f\in ACL(D)$ whose partial derivatives are locally $L^n-$integrable. 
\end{definition}
\begin{definition}[Quasiregular map]\label{quasiregular_map}
Let $D \subset \R^n$ be open. A map $f:D \to \R^n$ is quasiregular on $D$ if $f \in ACL^n(D)$ and there exists $K_O\ge1$ such that the following holds: 
\begin{equation}\label{eq:distortion_inequality}
|f'(x)|^n \le K_O J_f (x) \text{ for almost every } x \in D,
\end{equation}
where $f'(x)$ is the formal derivative of $f$ at $x$; $|f'(x)| = \sup_{|h|=1}|f'(x)h|$ is the operator norm of the formal derivative and $J_f (x)$ is the Jacobian determinant of $f$ at $x$. The smallest such $K_O$ for which \eqref{eq:distortion_inequality} holds is called the outer dilatation of $f$, denoted by $K_O(f)$.

If $f$ is quasiregular then it is also true that there exists $K_I \ge 1$ such that \[J_f(x) \le K_I l(f'(x))^n \text{ for almost every } x \in D,\] where $l(f'(x)) =  \inf_{|h|=1}|f'(x)h|$. The smallest such $K_I \ge 1$ for which the above holds is called the inner dilatation, denoted by $K_I(f)$. We call $K(f) = \max\{K_I(f), K_O(f)\}$ the (maximal) dilatation of $f$. We say that a map $f$ is $K$-quasiregular if $K(f)\le K$. 

Note the definition of quasiregularity may be extended to maps between Riemannian manifolds. However, we are only concerned with the case of maps from the $n-$sphere. Concretely, for a domain $\Omega \subset \overline{\R^n}$ we say that a non-constant map $f: \Omega \to \overline{\R^n}$ is quasiregular if $f^{-1}(\infty)$ is discrete in $\overline{\R^n}$ and $f$ is quasiregular, as in Definition \ref{quasiregular_map}, in the set $\Omega \setminus (f^{-1}(\infty) \cup \{\infty\})$. 
\end{definition}
In general, for an arbitrary set $A \subset \R^n$, we may say that a map $f$ is quasiregular on $A$ if there exists a domain $A'$ containing $A$ on which $f$ is quasiregular, as above. Finally, a quasiregular map $f:D\to \overline{\R^n}$ is called \textit{quasiconformal} if it is injective.

The following result about H\"{o}lder continuity can be found in \cite[Theorem III.1.11]{Rickman} and follows from the quasiregular version of Schwarz's lemma. 

\begin{theorem} \label{Holder_continuity_qr}
Let $f: G \to \R^n$ be a bounded quasiregular map where $G$ is a bounded domain containing a compact set $F$ and $n \ge 2$. Then there exists a constant $C$ and $\alpha = K_I(f)^{\frac{1}{1-n}}$ such that for all $x \in F$ and $y \in G$ \[|f(x)-f(y)| \le C|x-y|^\alpha.\] Moreover, $\alpha$ is the best possible H\"{o}lder exponent.  
\end{theorem}

\subsection{Uniform Perfectness and Uniform Disconnectedness} \label{sec:uni_perf_uni_dis}
\begin{definition}
We say that a metric space $(X,d)$ is $c-$\textit{uniformly perfect} if $c > 1$ is such that for all $x \in X$ and $0<r<\diam X$, \[B(x,r) \setminus B(x,r/c) \neq \emptyset.\] Any $c-$uniformly perfect metric space is perfect and is $c'-$uniformly perfect for all $c'>c$. In general, we say that a metric space is uniformly perfect if there exists some $c>1$ for which it is $c-$uniformly perfect. The middle-third Cantor set $\Cant$ is an example.
\end{definition}

\begin{definition}
We say that $(X,d)$ is a $c-$\textit{uniformly disconnected} metric space if $c >1$ is such that for all $x \in X $ and $0<r<\diam{X}$, there exists a set $A$ containing $x$ where $\diam{A} \le r$ and \[\dist{A, X\setminus A} \ge r/c.\] In general, we say that a metric space is uniformly disconnected set if it is $c-$uniformly disconnected for some $c>1$. Moreover, the middle-third Cantor set $\Cant$ is an example and the set $\{1/n: n\in \N\}$ is a non-example.
\end{definition}
An equivalent definition is the following and we will use this in Section \ref{sec:uni_perf_and_uni_dis}.
\begin{definition}[\cite{Heinonen}]
A metric space $(X,d)$ is uniformly disconnected if and only if there exists an $\epsilon>0$ such that no pair of distinct points $x,y \in X$ can be connected by an $\epsilon-$chain. An \textit{$\epsilon-$chain connecting $x$ and $y$} is a sequence of points $x = x_0,x_1, \dots , x_m, x_{m+1} = y$ satisfying $d(x_i,x_{i+1}) \le \epsilon d(x,y)$, for all $i \in \{0,\dots,m\}$.
\end{definition}
Uniform perfectness and uniform disconnectedness are both properties of a subspace of $\R^n$ that are invariant under quasiconformal maps of $\R^n$. See for example \cite{Heinonen}. We quote now a theorem of MacManus which we will use to prove Theorem \ref{theo:main_theorem} on $\R^2$. 
\begin{theorem}[\cite{MacManus}] \label{mac_theorem}

Let $F \subset \R^2$ be a non-empty, compact, uniformly disconnected and uniformly perfect set. Then there exists a quasiconformal map $g: \R^2 \to \R^2$ such that $g(F) = \Cant$. 
\end{theorem}
We say that a Cantor set $F \subset \R^n$ is \textit{tame} if there exists an ambient homeomorphism $g:~\!\!\R^n \to \R^n$ such that $g(F) = \Cant$. If the homeomorphism $g$ is also quasiconformal, then we say that $F$ is \textit{quasiconformally tame}. Therefore, MacManus' result implies that any non-empty, compact, uniformly disconnected and uniformly perfect set $F \subset \R^2$ is quasiconformally tame. 

\section{Realising All Dimensions} \label{sec:standard_cantor_set}
\subsection{Structure of the Proof of Theorem \ref{theo:main_theorem}} \label{sec:proof_structure_final_theo}
We now outline how we will prove Theorem \ref{theo:main_theorem}. Fixing $n \ge 2$, we will prove in Lemma \ref{cantor_set_theorem} that for any $0<h \le p < n$ we may construct a Cantor set $E \subset \R^n$ in such a way that
\begin{align*}
h &=\dim(E) \\
p &= \Pdim{E}.
\end{align*}
Then, in Theorem \ref{theo:final_theorem}, we will show that there exists an ambient quasiconformal map $\eta: \R^n \to \R^n$ such that $\eta(\Cant) = E$. We desire a map with this property because by a result of \cite{nicks_cantor_sets}, it follows that for all $n\ge 3$ there exists a hyperbolic uniformly quasiregular map $\tilde{q}: \R^n \to \R^n$ of polynomial type, where $J(\tilde{q})$ is a quasiconformally tame Cantor set. Thus, there exists some conjugate of $\tilde{q}$, say $q: \R^n \to \R^n$, such that $J(q) = \Cant$. Moreover, if we conjugate $q$ by the map $\eta$, to obtain the mapping $\eta q \eta^{-1}$, then the Julia set of $\eta q \eta^{-1}$ is $E$. This is sufficient to prove Theorem \ref{theo:main_theorem}, when $n \ge 3$. When $n=2$, there are many examples of hyperbolic quasiregular maps with Julia sets that are quasiconformally tame. For example, the polynomial $p(z) = z^2 +c$, where $c$ is not in the Mandelbrot set. Hence, one may perform similar conjugations as above to prove Theorem \ref {theo:main_theorem} when $n=2$. 

\subsection{A Thick-Thin Cantor Set Construction}\label{sec:thick_thin_constr}
In this section, we discuss a well-known Cantor set construction and show that one can design these Cantor sets in such a way that their Hausdorff and packing dimensions can be completely prescribed. One can find other references for these kinds of Cantor sets and their corresponding dimension formulae in \cite{Tricot} and \cite{Falconer}. 

Let $n \ge 1$ and let $P = \{0,1\}^n$. These are the $2^n$ vertices of $[0,1]^n$ and we label them $p_1, \dots, p_{2^n}$. We introduce a collection of mappings that will be important in our construction. All of the following similarities are defined on $\R^n$. Let \[m^c_i(x) = cx + (1-c)p_i,\] where $0<c<1/2$. In particular, we are interested in the case where $c$ takes on the values $r$ and $s$ where $0<r<s<1/2$. Note also that when $c=1/3$, the attractor set of the IFS $\{m^{1/3}_i : 1\le i \le 2^n\}$ is $\Cant^n$. 

Let $E_0 = [-\delta, 1+\delta]^n$ where $0<\delta < 1/(2s) -1$. Moreover, for $j \ge 1$ let $W^n_j = \{1,\dots, 2^n\}^j$ be the set of words of length $j$ formed from the alphabet $\{1,\dots, 2^n\}$. In addition, let \[\Lambda  = (\lambda_j)_{j \in \N}\] where $\lambda_j \in \{r,s\}$ for all $j \in \N$, be the sequence encoding the choice of contraction ratio at each level of construction. When we wish to truncate $\Lambda$, we will use the notation $\Lambda(k) = (\lambda_1, \dots, \lambda_k)$ to denote the sequence containing the first $k$ terms of $\Lambda$, for $k \in \N$. Using this notation, we employ the following shorthand: \[m^{\Lambda(k)}_w = m^{\lambda_1}_{w_1} \circ \dots \circ m^{\lambda_k}_{w_k},\] where $w \in W^n_k$.

Given the sequence $\Lambda$, we define the set $E_j$ for all $j \in \N$ as \[E_j = \bigcup_{w \in W^n_j} m^{\Lambda(j)}_{w}(E_0)\] and the Cantor set $E^n$ as \[E^n = \bigcap_{j=1}^\infty E_j.\] Note that the $j-$th level in the construction $E_j$ comprises $(2^n)^j$ cubes in $\R^n$. When $n \ge 2$, we can see that $E^n = E^1 \times \cdots \times E^1$, where $E^1 \subset \R$ is just the same style of construction as $E^n$, i.e they have the same $\Lambda$, but performed with collections of intervals in $\R$ instead of cubes in $\R^n$. Let
\begin{equation*} 
a_i = \prod_{j=1}^{i} \lambda_j. 
\end{equation*} Note that the side lengths of the cubes in $E_i$ are $a_i(1+2\delta)$, for all $i \in \N$.

Tricot \cite{Tricot} gave formulae for the upper and lower Minkowski dimensions of the construction $E^1$. It follows from his work that 
\begin{equation}\label{dim_formula_tricot_n}
\begin{aligned}
\UMdim{E^n} &= n \cdot \limsup_{i \to \infty} \frac{i \log 2}{- \log a_i}  \\
\LMdim{E^n} &= n \cdot \liminf_{i \to \infty} \frac{i \log 2}{- \log a_i}. 
\end{aligned}
\end{equation}

We have written the Cantor set as $E^n$ to make the dependence on $n$ clear but we will drop the superscript later. In the following result, we will show that one can choose the values $r$ and $s$ to obtain any desired combination of Hausdorff and packing dimension. We achieve these dimension values simultaneously by alternating between choosing $r$ and $s$ after rapidly lengthening time periods. Here is the statement of the result.
\begin{lemma} \label{cantor_set_theorem}
Let $h,p \in \R$ such that $0<h\le p<n$, where $n \in \N$. Then there exist values $0< r\le s < 1/2$ and a sequence $\Lambda = (\lambda_j)_{j \in \N}$, where $\lambda_j \in \{r,s\}$ for all $j$, such that for the corresponding Cantor set $E^n \subset \R^n$ from the construction above 
\begin{align*}
\dim(E^n) = h \textup{ and } \Pdim{E^n} = p.
\end{align*}
\end{lemma} 
In the proof of Lemma \ref{cantor_set_theorem}, we first prescribe the lower and upper Minkowski dimension of $E^n$, using \eqref{dim_formula_tricot_n}. Thus, the equality of lower Minkowski dimension with Hausdorff dimension, and upper Minkowski dimension with packing dimension should be justified. We do this briefly here with the following propositions. 
\begin{proposition}\label{prop:hdim=lmdim}
Let $n\in \N$ and $E^n$ be the Cantor set as above. Then, \[\dim(E^n) = \LMdim{E^n}.\]
\end{proposition}
\begin{proof}
Firstly, we assume $n=1$. Then $\dim(E^1) = \LMdim{E^1}$ can be seen in \cite{beardon} and \cite[Example 1]{Tricot}. Now consider $E^n = E^1 \times \cdots \times E^1$. It follows that \[\dim(E^n) \le \LMdim{E^n} = n\, \LMdim{E^1} = n \dim(E^1) \le \dim(E^n).\] The first inequality is always true for any bounded set and the final inequality comes from \cite[Product Formula 7.2]{Falconer}.
\end{proof}

To show that $\Pdim{E^n} = \UMdim{E^n}$, we use the following result which applies to the Cantor set $E^n$. We will justify that $E^n$ does indeed satisfy the hypothesis of the following Proposition in the proof of Lemma \ref{cantor_set_theorem}.  
\begin{proposition}[\textnormal{\cite[Corollary 3.9]{Falconer}}] \label{prop:pdim=umdim}
Let $A \subset \R^n$ be compact. If for all open $U$, where $U \cap A \neq \emptyset$, we have that $\UMdim{U \cap A} = \UMdim{A}$ then \[\UMdim{A} = \Pdim{A}.\]  
\end{proposition}
For the rest of the paper, we will drop the superscript to describe $E^n$, and just write $E$. It will be made clear to the reader whether we are working with $n=1$ or $n\ge2$.   

\begin{proof}[Proof of Lemma \ref{cantor_set_theorem}]
The system by which we choose between $r$ and $s$ is the following: for each $t \in \N$,  we swap the contraction ratio at level $t^t +1$ of the construction. Firstly, we start with $\lambda_1 = s$. Then, on level $2$, since $2 = 1^1 +1$, we swap to $\lambda_2 = r$. Then choose $\lambda_j = r$ for all $j \in \{2,3,4 = 2^2\}$. Then for all $j\in \{2^2 +1, \dots , 3^3\},$ choose $\lambda_j = s$. Then for all $j\in \{3^3 +1, \dots , 4^4\},$ choose $\lambda_j = r$. And so on for $j \in \N$. 

Of course, one can see from the formulae in \eqref{dim_formula_tricot_n} that we need to examine the expression 
\begin{equation}\label{dim_formula0}
A_i = \frac{i \log 2}{- \log a_i}
\end{equation}
and how it behaves as $i$ approaches infinity, according to our choice of $\Lambda$. Let \[K_i = \card{ \{j \le i : \lambda_j = s, \, j \in \N\}}.\] In other words, at level $E_i$ in the construction, $K_i$ is the number of times $s$ has been chosen. Writing $a_i$ in terms of $K_i$, we get the following 
\begin{equation} \label{dim_formula}
a_i =  r^{(i-K_i)} s^{K_i}.
\end{equation}
\noindent Substituting \eqref{dim_formula} into \eqref{dim_formula0}, we get 
\begin{equation}\label{eq:dim_formula_e}
A_i = \frac{-i \log 2}{K_i\log s + (i - K_i)\log r}.
\end{equation}

We claim that our choice of $\Lambda$ gives rise to two subsequences, $(K_{t_l})_{l \in \N}$ and $(K_{p_l})_{l\in \N}$, where $K_{t_l}/t_l \to 0$ and $K_{p_l}/p_l \to 1$ as $l$ approaches infinity. After proving this claim, we justify why this implies that we can completely prescribe the upper and lower Minkowski dimension of the set $E$ by adjusting $r$ and $s$. We then conclude the proof by showing that these two dimension values of the set $E$ coincide with packing and Hausdorff dimension, respectively.

Recall that in the construction of $E$ we make a change between scaling by $r$ or $s$ when $i=t^t +1$ for $t\in \N$, and we start by choosing $\lambda_1 = s$. Let $t_l = (2l)^{2l}$, and $p_l = (2l+1)^{2l+1}$ for $l \in \N$. These represent the levels in the construction which directly precede a swap between $r$ and $s$. Note that we have the equality $K_{t_l} = K_{(2l-1)^{2l-1}}$ since by definition, for every $j \in \{(2l-1)^{2l-1} + 1, \dots, (2l)^{2l}\}$, we have $\lambda_j = r$. Therefore, $K_j = K_{(2l-1)^{2l-1}}$. Thus, \[\frac{K_{t_l}}{t_l} = \frac{K_{(2l-1)^{2l-1}}}{(2l)^{2l}} \le \frac{(2l-1)^{2l-1}}{(2l)^{2l}} \to 0,\] as $l \to \infty$. Now, consider \[\frac{K_{p_l}}{p_l} = \frac{1 + \sum_{n=1}^{l} ((2n+1)^{2n+1} - (2n)^{2n})}{(2l +1)^{2l+1}}\ge \frac{{(2l +1)^{2l+1}} - (2l)^{2l}}{(2l +1)^{2l+1}} = 1 - \frac{(2l)^{2l}}{(2l +1)^{2l+1}}\to 1,\] as $l \to \infty$. Hence, \[A_{p_l} = \frac{-p_l \log 2}{K_{p_l}\log s + (p_l - K_{p_l})\log r} = \frac{-\log 2}{\frac{K_{p_l}}{p_l}\log s + (1- \frac{K_{p_l}}{p_l})\log r} \to \frac{-\log 2}{\log s},\] and \[A_{t_l}=\frac{-\log 2}{\frac{K_{m_l}}{m_l}\log s + (1- \frac{K_{m_l}}{m_l})\log r}\to \frac{-\log 2}{\log r},\] as $l \to \infty$. Moreover, from \eqref{eq:dim_formula_e}, for all $i \in \N$ \[\frac{-\log 2}{\log r} \le A_i \le  \frac{-\log 2}{\log s}.\] 
Finally, using \eqref{dim_formula_tricot_n} and \eqref{dim_formula0} we can conclude that  
\begin{align*}
\UMdim{E} &= n \cdot \limsup _{i \to \infty} A_i = \frac{-n\log 2}{\log s} \\ 
\LMdim{E} &= n \cdot \liminf _{i \to \infty} A_i = \frac{-n\log 2}{\log r}.
\end{align*}
Therefore, given values $h$ and $p$, one can choose $r = 2^{-n/h}$ and $s = 2^{-n/p}$ to get that $h  = \LMdim{E}$ and $p=\UMdim{E}$. It follows immediately by Proposition \ref{prop:hdim=lmdim} that $h = \dim(E)$. Moreover, assuming that $E$ satisfies the conditions of Proposition \ref{prop:pdim=umdim}, we have that $p = \Pdim{E}$. We justify this assumption now, and this will complete the proof. 

Let $U \subset \R^n$ be an open set such that $U \cap E \neq \emptyset$. Recall that $E = \bigcap_{j=1}^\infty E_j$ where $E_i$ is a union of $2^{in}$ cubes of side length $a_i(1+2\delta)$. The side lengths approach $0$ as $i \to \infty$ implying there exists $m \in \N$ large enough such that one of the $2^{mn}$ cubes $I \subset E_m$ is contained in $U$. By the formulae in \eqref{dim_formula_tricot_n}, it follows that we have $\UMdim{E} = \UMdim{E \cap I}$. From the preceding reasoning and the fact that $\UMdim{A} \le \UMdim{B}$, when $A \subset B \subset \R^n$, it follows that \[\UMdim{E} = \UMdim{E \cap I} \le \UMdim{E \cap U} \le \UMdim{E},\] so $E$ satisfies the hypothesis of Proposition \ref{prop:pdim=umdim}.
 \end{proof}

\subsection{Uniformising Cantor sets}\label{sec:g_v_cantor_sets}
This section is devoted to proving the following result:  
\begin{theorem} \label{theo:final_theorem}
Let $E \subset \R^n$ be the Cantor set produced from Lemma \ref{cantor_set_theorem}. Then there exists a quasiconformal map $\eta:\R^n \to \R^n$ such that $\eta(\Cant) = E$. 
\end{theorem}
Note that we abuse notation slightly and identify $\Cant \times \{(0, \dots,0)\}$ with $\Cant$ when working with $n >1$.
\begin{proof}[Proof of Theorem \ref{theo:final_theorem}]
The strategy is to construct two ambient quasiconformal maps. Firstly, a quasiconformal map $\phi:\R^n \to \R^n$, with the property \[\phi(\Cant) = \Cant^n.\] Secondly, a quasiconformal map $g: \R^n \to \R^n$ with the property that \[g(\Cant^n) = E.\] Thus, the quasiconformal map $\eta = g \circ \phi$ sends $\Cant \to E$ and is our desired mapping.

We begin by constructing the map $\phi$. Recall the set $E_0 = [-\delta, 1+\delta]^n$, where $0<\delta < 1/(2s) -1$. The set $\{m^{1/3}_i: 1\le i \le 2^n\}$ is the set of similarity transformations whose attractor is $\Cant^n$. Specifically, we call \[M_j = \bigcup_{w \in W^n_j} m^{1/3}_w(E_0)\] and \[\Cant^n = \bigcap_{j = 1}^\infty M_j,\] where $m^{1/3}_w = m^{1/3}_{w_1} \circ \cdots \circ m^{1/3}_{w_j}$ and $w_i \in \{1,\dots,2^n\}$ for all $i$ such that $1\le i \le j$. 

However, we write $\{\psi_1, \psi_2\}$ as the mappings of $\R^n$ generating $\Cant \subset [0,1] \times \{(0, \dots, 0)\}$. Specifically, $\psi_1(x) =  x/3 $ and $\psi_2(x) =  x/3 + (2/3,0,\dots,0)$. We can write $\Cant$ as \[\Cant = \bigcap_{j=1}^\infty \Cant_j,\] where \[\Cant_j = \bigcup_{w \in W^1_j} \psi_w(E_0),\] and \[\psi_w = \psi_{w_1}\circ \psi_{w_2}\circ \cdots \circ \psi_{w_{j}},\] with $w \in W^1_j = \{1,2\}^j$. 

We aim to use a method like that of Gehring and V\"{a}is\"{a}l\"{a} in \cite{g-v} but at each stage of the construction we introduce only two `daughter' cubes rather than $2^n$. 
However, it is true that \[\Cant = \bigcap_{j=1}^\infty \mathcal{C}_{jn},\] where $\mathcal{C}_{jn}$ contains $2^{jn} = (2^n)^j$ cubes of side length $(1+2\delta)/3^{jn}$. In other words, the IFS $\{\psi_w: w \in W_n^1\}$ acting on $E_0$ still has attractor set $\Cant$ even though now our IFS comprises $2^n$ maps. In particular, this is important because we desire a one-to-one correspondence between the number of daughter cubes in the construction of $\Cant$ and that of $\Cant^n$. Consequently, one can argue analogously to Gehring and V\"{a}is\"{a}l\"{a}, \cite{g-v}, that there exists a quasiconformal mapping $\phi: \R^n \to \R^n$ such that $\phi(\Cant) = \Cant^n$ for all $n\ge 2$. We explain this in more detail now. 

\begin{figure}
    \centering
    
\begin{tikzpicture}
\draw (-0.1,-0.1) rectangle (3.1,3.1);
%for \x in {1,2,3} {
\draw (-0.1/3 +2,-0.1/3) rectangle (3.1/3 + 2,3.1/3);
\draw (-0.1/3,-0.1/3) rectangle (3.1/3,3.1/3);
\fill[black!100] (-0.1/3^2,-0.1/3^2) rectangle (3.1/3^2,3.1/3^2);
\fill[black!100] (2/3-0.1/3^2,-0.1/3^2) rectangle (2/3+ 3.1/3^2,3.1/3^2);
\fill[black!100] (-0.1/3^2 +2,-0.1/3^2) rectangle (3.1/3^2 + 2,3.1/3^2);
\fill[black!100] (-0.1/3^2 +2+2/3,-0.1/3^2) rectangle (3.1/3^2 + 2+2/3,3.1/3^2);
%\draw[-] (-0.5,0) -- (3.5,0);
%\draw[-] (0,-0.5) -- (0,3.5);
%}

\draw (4.9,-0.1) rectangle (8.1,3.1);
\fill[black!100](5-0.1/3,-0.1/3) rectangle (5+3.1/3,3.1/3);
\fill[black!100] (5-0.1/3 +2,-0.1/3) rectangle (5+3.1/3 + 2,3.1/3);
\fill[black!100](5-0.1/3,2-0.1/3) rectangle (5+3.1/3,2+3.1/3);
\fill[black!100] (5-0.1/3 +2,2-0.1/3) rectangle (5+3.1/3 + 2,2+3.1/3);
%\foreach \x in {0,2.3} {
%\fill[black!100] (5.1 + \x,0.1) rectangle (5.6 + \x,0.6);
%\fill[black!100] (5.1 + \x,2.4) rectangle (5.6  + \x , 2.9);
%}
\draw[->] (3.5,1.6) -- (4.5,1.6)  node[midway, above] {$\phi_1$};
\draw[<-] (3.5,1.4) -- (4.5,1.4) node[midway, below] {$\phi_1^{-1}$};
\end{tikzpicture}
\caption{The first level of the construction in the plane of the quasiconformal map $\phi$}
\label{fig:phi_map}
\end{figure}
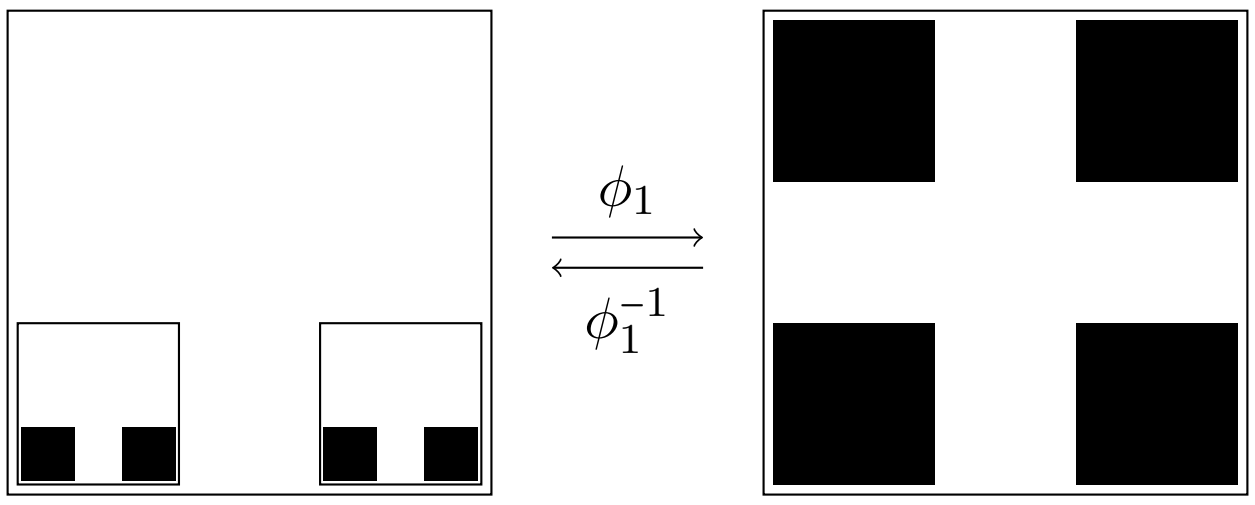

We relabel the IFS $\{\psi_w: w \in W^1_n\}$ as $\{\zeta_i: 1\le i \le 2^n\}$. Note that $\Cant_n = \bigcup_{i=1}^{2^n} \zeta_i(E_0)$. We define a map $\phi_1:\R^n \to \R^n$ to be the identity outside of $E_0$. For all $x \in \zeta_i(E_0)$, where $1\le i \le 2^n$, we define \[\phi_1(x) = m^{1/3}_i \circ \zeta_i^{-1}(x).\] See Figure \ref{fig:phi_map}. The map $\phi_1$ sends each of the small black squares on the left-hand side onto each of the four on the right. Moreover, $\phi_1$ can be extended to a homeomorphism of $\R^n$ in such a way that is piecewise linear on the region $E_0 \setminus \Cant_n$, which is the white region inside the left outer square of Figure \ref{fig:phi_map}. It follows that $\phi_1$ is $K-$quasiconformal for some $K\ge1$. Note that the extension of $\phi_1$, mentioned above, is possible because $\Cant_n$ lies in the interior of $E_0$. This explains our choice to work with the set $E_0$ rather than $[0,1]^n$. 

Now we begin to define a sequence of mappings $\{\phi_j: j \in \N\}$ all of which are $K-$~quasiconformal. This sequence will converge uniformly to a limit mapping which must also be $K-$quasiconformal. This will be our desired mapping $\phi$. 

We define $\phi_{j+1}$ inductively, for all $j \in \N$. Given a homeomorphism $\phi_j$, we then define for all $x \in \R^n \setminus \Cant_{jn}$ that $\phi_{j+1}(x) = \phi_j(x)$. Now, let $x \in \zeta_w(E_0) \subset \Cant_{jn}$, for some $w \in W^n_j$ where $w = w_1 w_2 \cdots w_j$. Note that $\zeta_w = \zeta_{w_1}\circ \cdots \circ \zeta_{w_j}$, where $w_i \in \{1,\dots, 2^n\}$ for all $i$ such that  $1\le i\le j$. We define \[\phi_{j+1}(x) = m^{1/3}_{w_1} \circ \phi_j \circ \zeta^{-1}_{w_1}.\]  Then, as $\phi_j$ locally consists of compositions of $\phi_1$ with similarity mappings, it must be the case that $\phi_j$ is $K-$quasiconformal for $j \ge 1$. Finally, if we consider the $K-$quasiconformal limit mapping $\phi:\R^n \to\R^n$, we see that for all $j \in \N$, \[\phi(\Cant_{jn}) = M_j.\] Thus, $\phi(\Cant) = \Cant^n$, and we are finished with the construction of $\phi$.

Now, we turn our attention to constructing the quasiconformal map $g: \R^n \to \R^n$ such that $g(\Cant^n)$ is equal to the Cantor set $E$. Our goal is to define a sequence of maps $g_j:\R^n \to \R^n$, where $g_j|_{\R^n \setminus E_0}$ is the identity map, $g_j(M_j) = E_j$ and \[g_{j+1}(E_0 \setminus M_{j}) = g_j(E_0 \setminus M_{j}).\] In addition, we want that $g_j$ is $K'-$quasiconformal for all $j \in \N$, for some $K'\ge 1$.

\captionsetup[subfigure]{labelfont=rm}
\begin{figure}
    \centering
\begin{subfigure}{0.9\textwidth}    
\centering
\begin{tikzpicture}
\draw (-0.1,-0.1) rectangle (3.1,3.1);
\fill[black!100](-0.1/3,-0.1/3) rectangle (3.1/3,3.1/3);
\fill[black!100] (-0.1/3 +2,-0.1/3) rectangle (3.1/3 + 2,3.1/3);
\fill[black!100](-0.1/3,2-0.1/3) rectangle (3.1/3,2+3.1/3);
\fill[black!100] (-0.1/3 +2,2-0.1/3) rectangle (3.1/3 + 2,2+3.1/3);

\draw (4.9,-0.1) rectangle (8.1,3.1);
\fill[black!100](5-0.1/15,-0.1/15) rectangle (5+3.1/15,3.1/15);
\fill[black!100] (5-0.1/15 +2.8,-0.1/15) rectangle (5+3.1/15 + 2.8,3.1/15);
\fill[black!100](5-0.1/15,2.8-0.1/15) rectangle (5+3.1/15,2.8+3.1/15);
\fill[black!100] (5-0.1/15 +2.8,2.8-0.1/15) rectangle (5+3.1/15 + 2.8,2.8+3.1/15);

%\foreach \x in {0,2.7} {
%\fill[black!100] (5.1 + \x,0.1) rectangle (5.3 + \x,0.3);
%\fill[black!100] (5.1 + \x,2.7) rectangle (5.3  + \x , 2.9);
%}

\draw[->] (3.5,1.6) -- (4.5,1.6)  node[midway, above] {$f_r$};
\draw[<-] (3.5,1.4) -- (4.5,1.4) node[midway, below] {$f_r^{-1}$};

\end{tikzpicture}
\caption{The construction in the plane of the quasiconformal map $f_r$}
\label{fig:r_map}
\vspace{0.5cm}
\end{subfigure}
\begin{subfigure}{0.9\textwidth}  
    \centering
    
\begin{tikzpicture}
\draw (-0.1,-0.1) rectangle (3.1,3.1);
\fill[black!100](-0.1/3,-0.1/3) rectangle (3.1/3,3.1/3);
\fill[black!100] (-0.1/3 +2,-0.1/3) rectangle (3.1/3 + 2,3.1/3);
\fill[black!100](-0.1/3,2-0.1/3) rectangle (3.1/3,2+3.1/3);
\fill[black!100] (-0.1/3 +2,2-0.1/3) rectangle (3.1/3 + 2,2+3.1/3);

\draw (4.9,-0.1) rectangle (8.1,3.1);
\fill[black!100](5-0.1/2.2,-0.1/2.2) rectangle (5+3.1/2.2,3.1/2.2);
\fill[black!100] (5-0.1/2.2 +1.63,-0.1/2.2) rectangle (5+3.1/2.2 + 1.63,3.1/2.2);
\fill[black!100](5-0.1/2.2,1.63-0.1/2.2) rectangle (5+3.1/2.2,1.63+3.1/2.2);
\fill[black!100] (5-0.1/2.2 +1.63,1.63-0.1/2.2) rectangle (5+3.1/2.2 + 1.63,1.63+3.1/2.2);

\draw[->] (3.5,1.6) -- (4.5,1.6)  node[midway, above] {$f_s$};
\draw[<-] (3.5,1.4) -- (4.5,1.4) node[midway, below] {$f_s^{-1}$};

\end{tikzpicture}
\caption{The construction in the plane of the quasiconformal map $f_s$}
\label{fig:s_map}
\end{subfigure} 
\caption{}
\end{figure}

We define $g_0: \R^n \to \R^n$ as the identity map.  Let the map $f_r:\R^n \to \R^n$ be the identity on $\R^n \setminus E_0$. We define $f_r$ in such a way that each of the $2^n$ cubes in $M_1$ is mapped via a similarity on to a corresponding cube of side length $(1+2\delta)r$. In other words, for $x \in m^{1/3}_i(E_0)$, where $1\le i \le 2^n$, \[f_r(x) = m^r_i \circ (m^{1/3}_i)^{-1}(x).\] See Figure \ref{fig:r_map}.

Analogously, we define a map $f_s$. Let $f_s:\R^n \to \R^n$ be the identity on $\R^n \setminus E_0$ and map each of the $2^n$ cubes in $M_1$ via a similarity on to a corresponding cube of side length $(1+2\delta)s$. In other words, for $x \in m^{1/3}_i(E_0)$, where $1\le i \le 2^n$, \[f_s(x) = m^s_i \circ (m^{1/3}_i)^{-1}(x).\] See Figure \ref{fig:s_map}.

Both $f_r$ and $f_s$ can be defined so that each is a piecewise linear homeomorphism on $E_0 \setminus M_1$. Consequently, both maps must be $K'$-quasiconformal on $\R^n$, for some $K' \ge 1$. 

Let $g_1 = f_s$. Let $g_2$ be defined so that for all $x \in \R^n \setminus M_1$ we have that $g_2(x) = g_1(x)$. For $x \in M_1$, in particular where $x \in m^{1/3}_{w_1}(E_0)$ with $w_1\in W^n_1$, \[g_2(x) =  m^s_{w_1} \circ f_r \circ (m^{1/3}_{w_1})^{-1}(x).\] Similarly, let $g_3(x) = g_2(x)$ for all $x \in \R^n \setminus M_2$. Moreover, for $x \in M_2$, where $x \in m^{1/3}_w(E_0)$, with $w_1w_2= w \in W^n_2$, we define $g_3$ as \[g_3(x) = m^s_{w_1} \circ m^r_{w_2} \circ f_r \circ (m^{1/3}_{w_2})^{-1} \circ (m^{1/3}_{w_1})^{-1} (x).\]

Recall that $\Lambda$ was the infinite sequence encoding the choice of scale factor $r$ or $s$. Moreover, $\Lambda(k)$ for some $k \in \N$, denotes the first $k$ terms of $\Lambda$. 

Finally, in general, for the homeomorphism $g_{j+1}:\R^n \to \R^n$ we define $g_{j+1}(x) = g_j(x)$, for all $x\in \R^n \setminus M_j$, where $j \in \N$. Now let $x \in m^{1/3}_w(E_0)$ where $w \in W^n_{j}$. Then, define \[g_{j+1}(x) = m_{w}^{\Lambda(j)} \circ f_{\lambda_{j+1}} \circ (m^{1/3}_w)^{-1}(x),\] where \[(m^{1/3}_w)^{-1} = (m^{1/3}_{w_1} \circ \cdots \circ m^{1/3}_{w_j})^{-1} = (m^{1/3}_{w_j})^{-1} \circ \cdots \circ (m^{1/3}_{w_1})^{-1}.\] Note that $g_{j+1}$ maps $M_{j+1}$ onto $E_{j+1}$. 

Moreover, since $m_{w}^{\Lambda(j)}$ and $(m^{1/3}_w)^{-1}$ are similarities for all $j$ and $w$, we have that $g_{j}$ is $K'-$quasiconformal for all $j$. Therefore, the limit mapping $g:\R^n \to \R^n$ which maps $\Cant^n$ to $E$ is also $K'-$quasiconformal.

In conclusion, we have shown that for any $n \ge 2$, there exists a quasiconformal mapping~$\eta = g \circ \phi: \R^n \to \R^n$ such that \[\eta (\Cant) = E.\] This proves Theorem \ref{theo:final_theorem}.
\end{proof}

\begin{proof}[Proof of Theorem \ref{theo:main_theorem}]
Let $h,p \in \R$ where $0<h\le p < n$. Firstly, assume $n =2$. By Lemma ~\ref{cantor_set_theorem}, there exists a Cantor set $E \subset \R^2$ such that $\dim(E) = h$ and $\Pdim{E} = p$. Next, choose a value $c \in \C$ not lying in the Mandelbrot set. Consequently, the Julia set of the polynomial $\alpha(z) = z^2 +c$ is a Cantor set. In particular, it is well known that $J(\alpha)$ is uniformly perfect and uniformly disconnected. Thus, by Theorem \ref{mac_theorem} there exists a quasiconformal map $g:\R^2 \to \R^2$ such that $g(J(\alpha)) = \Cant$. Also, by Theorem \ref{theo:final_theorem}, there exists a quasiconformal $\eta:\R^2 \to \R^2$ such that $\eta(\Cant) = E$. Thus, the uniformly quasiregular mapping \[f = \eta \circ g \circ \alpha \circ (\eta \circ g)^{-1}\] has Julia set equal to $E$ and the result follows for $n=2$. Note, $\alpha$ is always a hyperbolic quadratic map whenever $c \in \C$ is not an element of the Mandelbrot set. Therefore, it follows that $f$ is hyperbolic, of polynomial type and $\deg(f) =2$.

Now, let $h,p \in \R$ where $0<h\le p < n$ but $n \ge 3$. We again obtain from Lemma \ref{cantor_set_theorem} a Cantor set $E \subset \R^n$ with prescribed dimensions and, from Theorem \ref{theo:final_theorem}, a quasiconformal map $\eta:\R^n \to \R^n$ such that $\eta(\Cant) = E$. As alluded to in the beginning of Section \ref{sec:standard_cantor_set}, by a construction in  \cite{nicks_cantor_sets}, for all $n\ge 3$ there exists a hyperbolic uniformly quasiregular map $\tilde{q}: \R^n \to \R^n$ of polynomial type, where $J(\tilde{q})$ is the attractor of $2^{n-1}$ contractive similarities, all sharing the same contraction ratio. In particular, there exists a closed cube $A \subset \R^n$ such that the image of $A$ under each of these similarities lies in the interior of $A$ and the images are pairwise disjoint. Therefore, by an argument similar to that used in the construction of the map $\phi$ in Theorem \ref{theo:final_theorem}, there must be a quasiconformal map $\tilde{\phi}:\R^n\to \R^n$ where $\tilde{\phi}(\Cant) =  J(\tilde{q})$. Thus, $J(\tilde{q})$ is a quasiconformally tame Cantor set, meaning that the map $q = (\tilde{\phi})^{-1} \tilde{q} \tilde{\phi}: \R^n \to \R^n$ is such that $J(q) = \Cant$. Following the same reasoning as in the $n=2$ case, we can conclude that there exists a hyperbolic uniformly quasiregular map $f = \eta \circ q \circ \eta^{-1}:\R^n \to \R^n$ where $J(f) = E$. This completes the proof.
\end{proof}

\section{Local vs Global Dimension} \label{sec:local_dim}
In this section, we are interested in exploring the possible differences between the `local' dimension and `global' dimension of the Julia set of a uniformly quasiregular map $f$. We use the term local dimension to mean the dimension of $U \cap J(f)$, where $U$ is some open set intersecting the Julia set. We now compare the two quantities $\dim (U \cap J(f))$ and $\dim (J(f))$. The local Hausdorff dimension of a Julia set of a rational map of the Riemann sphere is completely uniform throughout the Julia set and equal to the global Hausdorff dimension of the Julia set. On the other hand, for uniformly quasiregular maps, $\dim (U \cap J(f))$ and $\dim (J(f))$ can vary greatly, as we will see shortly. Before we begin the proofs, we remark that the two results proved in this section, Theorem \ref{cor:large_small_local_dim} and Theorem \ref{lower_bound_local_dimension}, are stated in terms of Hausdorff dimension but both also hold for packing dimension. Theorem \ref{lower_bound_local_dimension}, in particular, can be proved with a packing dimension version of Lemma \ref{lem:hdim_holder} which follows from Proposition $3.8$ and Section $3.2$(iv) in \cite{Falconer}.

\begin{proof}[Proof of Theorem \ref{cor:large_small_local_dim}]
We know from Lemma \ref{cantor_set_theorem} that given any $p \in (0,n)$ there exists a Cantor set $F \subset \R^n$ such that $\Pdim{F}= p$. Therefore, choose $F_1 \subset [0,1]^n$ to be such a set with packing dimension $p_1< \epsilon$, for some $\epsilon > 0$. Note that $\dim F_1 \le p_1$, and we will write $\dim F_1 = h_1$ from now on. We then choose such a set $F_2 \subset [2,3]^n$ with the property that $\dim(F_2) = h_2 > n- \epsilon$. Of course, $h_2 \le \Pdim{F_2}$ and we write $\Pdim{F_2} = p_2$. 

Recall that $\psi_1(x) =  x/3 $ and $\psi_2(x) =  x/3 + (2/3,0,\dots,0)$ and the IFS $\{\psi_1,\psi_2\}$ has unique attractor set $\Cant \subset [0,1] \times \{(0, \dots, 0)\}$. 

It follows from Theorem \ref{theo:final_theorem} that there exists a quasiconformal map $\eta$ of $\R^n$ such that $\eta(F_1) = \psi_1(\Cant)$ and $\eta(F_2) = \psi_2(\Cant)$. In particular, $\eta$ maps $F_1 \cup F_2$ on to $\Cant$. As in the proof of Theorem \ref{theo:main_theorem}, it follows from the result in \cite{nicks_cantor_sets} that there must exist a hyperbolic uniformly quasiregular map $f:\R^n \to \R^n$ of polynomial type whose Julia set is $F_1 \cup F_2$. It is true that \[\Pdim{J(f)} = p_2 \ge \dim(J(f)) = \max \{\dim(F_1), \dim(F_2)\} = h_2 > n-\epsilon\] and for every $U$ where $U \cap F_1 \neq \emptyset$ and $U \cap F_2 = \emptyset$, we have that \[\dim(U \cap J(f)) \le \Pdim{U \cap J(f)} \le p_1 < \epsilon. \qedhere\]  
\end{proof}

We now prove Theorem \ref{lower_bound_local_dimension}. For the proof we will need the following result which captures how Hausdorff dimension varies under $\alpha-$H\"{o}lder continuous maps.
\begin{lemma}[\textup{\cite[Proposition 2.3, p.32]{Falconer}}] \label{lem:hdim_holder}
Let $f:F \subset \R^n \to \R^m$ satisfy $|f(x)-f(y)|\le C |x-y|^\alpha$ for all $x,y \in F$. Then \[\dim(f(F)) \le (1/\alpha)\dim(F).\]
\end{lemma}

\begin{proof}[Proof of Theorem \ref{lower_bound_local_dimension}]
Firstly, if $J(f) = \Rexn$, then the result is true immediately since $J(f) \cap U = U$ and $\dim(U) = n = \dim(\overline{\R^n})$. We assume that $J(f) \neq \overline{\R^n}$. As a result, we may assume without loss of generality that $J(f)$ is bounded by conjugating $f$ by an appropriate M\"{o}bius transformation. Moreover, we know that $f$ restricted to its Julia set must be $\alpha-$H\"{o}lder continuous where $\alpha = K_I(f)^{\frac{1}{1-n}}$. See Section \ref{sec:prelims}, Theorem \ref{Holder_continuity_qr}. For all $m\in \N$ we have the following chain of inequalities \[K_I(f^m) \le K(f^m) \le K.\] Consequently, \[\alpha_m = K_I(f^m)^{\frac{1}{1-n}} \ge K^{\frac{1}{1-n}} =: \beta,\] for all $m \in \N$. Therefore, if $f^m$ is $\alpha_m-$H\"{o}lder continuous then it must also be $\beta-$H\"{o}lder continuous. Moreover, since $f$ is uniformly quasiregular, $f^m$ is $\beta-$H\"{o}lder continuous on $J(f)$, for all $m \in \N$. 

We can use the fact that $\bigcup_{m=0}^\infty f^m(U \cap J(f)) = J(f)$, see \cite{Hinkkanen_Martin_Mayer}, and that Hausdorff dimension is countably stable to obtain the following: \[\dim(J(f)) = \dim \left(\bigcup_{m=0}^{\infty} f^m(U \cap J(f)) \right) \le \sup_{m \in \N_0} \{\dim(f^m(U \cap J(f)))\}.\] However, since all our iterates are $\beta-$H\"{o}lder continuous on $J(f)$, by Lemma \ref{lem:hdim_holder} they can only distort the dimension by a controlled amount. Specifically, we can write the inequality \[\dim(f^m(U \cap J(f))) \le \dim(U \cap J(f)) \cdot K^{\frac{1}{n-1}},\] for all $m \in \N$. Finally, we may conclude the statement of the theorem from the last two inequalities. 
\end{proof}

\section{Uniform Perfectness and Disconnectedness} \label{sec:uni_perf_and_uni_dis}
A corollary of Theorem \ref{theo:final_theorem} is that the Cantor set $E \subset \R^n$ is uniformly perfect and uniformly disconnected. See Section \ref{sec:prelims} for the definitions. This follows from the fact that $\Cant$ is both uniformly perfect and uniformly disconnected and that these two properties are invariant under quasiconformal maps of $\R^n$. See for example Sections $11$ and $14$ of \cite{Heinonen}.

However, when we began this work, we designed the Cantor set $E$ with the intention that it would already satisfy both properties. Thus, we did in fact prove this directly and we include the relevant proofs for the reader's interest. We leave the proofs until the end of this section. Until then, we discuss the consequences of a result by Vellis \cite{Vellis} on the uniformisation of Cantor sets. We will justify what can be concluded about possible dimensions of Julia sets from this result. We hope this short discussion will illustrate how Theorem \ref{theo:main_theorem} completes the picture. To this end, we quote Vellis' result:
\begin{theorem}[\cite{Vellis}] \label{vellis_theorem}
Let $n\ge3$ and let $F \subset \R^n$ be a non-empty, compact, uniformly disconnected and uniformly perfect set. Then there exists a quasiconformal map $g: \R^{n+1} \to \R^{n+1}$ such that $g(F) = \Cant$. 
\end{theorem}
The need to raise the dimension of the space in Vellis' result partly arises from the existence of wild Cantor sets in $\R^n$ for all $n \ge 3$. Recall that a Cantor set $F \subset \R^n$ is \textit{tame} if there exists a homeomorphism $g: \R^n \to \R^n$ such that $g(F) = \Cant$. If a Cantor set is not tame, we say that it is \textit{wild}. A famous example is Antoine's necklace, $A \subset \R^3$, which is a compact, uniformly perfect and uniformly disconnected, wild Cantor set \cite{antoine_necklace}. Moreover, we call a Cantor set $F \subset \R^n$ \textit{quasiconformally tame} if the homeomorphism $g$ is also quasiconformal. In \cite{FletcherVellis}, they give an example of a compact, uniformly perfect and uniformly disconnected, tame Cantor set, that is not quasiconformally tame.

Vellis' result can be used to obtain a similar type of result to Theorem \ref{theo:main_theorem}. Let $E \subset \R^n$ be a Cantor set like those designed in Section \ref{sec:thick_thin_constr}. By the results proved later on in this section, $E$ is both uniformly perfect and uniformly disconnected. Moreover, by Lemma \ref{cantor_set_theorem} we can prescribe the packing and Hausdorff dimension of $E$. Thus, by the same kind of conjugation argument like that used in Theorem \ref{theo:main_theorem}, now employing Vellis' uniformising map, the following is true: let $h,p \in \R$ such that $0 < h\le p <n$. Then there exists a hyperbolic uniformly quasiregular $f:\R^{n+1} \to \R^{n+1}$ of polynomial type such that $\dim(J(f)) = h$ and $\Pdim{J(f)} = p$. This means already that many combinations of Hausdorff and packing dimension can be attained by Julia sets. However, given $n\ge 3$, this does not attain all possible combinations. This is why Theorem \ref{theo:final_theorem} is necessary, i.e showing that $E$ is quasiconformally tame in $\R^n$, to be able to conclude Theorem \ref{theo:main_theorem}.

We move on now to the direct proof of the fact that the Cantor set $E$ is uniformly perfect and uniformly disconnected. Our strategy is to first prove two lemmas that show both uniform perfectness and uniform disconnectedness are preserved under Cartesian products. Then, with this established, we show directly that $E$ has the desired properties when $E \subset \R^n$, when $n=1$. Then the case for higher dimensions, when $n \ge 2$, will follow from the lemmas just mentioned. This is because $E = E^1 \times \cdots \times E^1$, where $E^1 \subset \R$ is just the same style of construction as $E$ but performed with collections of intervals in $\R$ instead of cubes in $\R^n$. See Section \ref{sec:thick_thin_constr} for the details. 

\begin{lemma}\label{lem:product_up_set}
Let $A \subset \R^n$ and $B \subset \R^m$ be $c_A$ and $c_B-$uniformly perfect sets, respectively, where $c_A\ge c_B >1$ and $n, m \ge 1$. Then $A \times B \subset \R^{n+m}$ is $c_B-$uniformly perfect.  
\end{lemma}
\begin{proof}
Let $r>0$, $\alpha \in A \times B$ and consider $B^{n+m}(\alpha, r)$, an $(n+m)-$dimensional ball of radius $r$ around $\alpha$. Let $\alpha = (a,b)$ for unique $a \in A$ and $b \in B$. Since $B$ is uniformly perfect, there exists a point $b' \in B$ such that $b' \in B^m(b,r) \setminus B^m(b,r/c_B)$. Note that $(a,b') \in A \times B$ and $r/c_B \le |(a,b')-(a,b)| = |b'-b|<r$. All together this implies that \[(a,b') \in B^{n+m}(\alpha,r)\setminus B^{n+m}(\alpha,r/c_B).\] Since $r$ and $\alpha$ were arbitrary, we can conclude that $A \times B$ is $c_B-$uniformly perfect. 
\end{proof}

\begin{lemma}\label{lem:product_ud_set}
Let $A \subset \R^n$ and $B \subset \R^m$ be bounded sets which are $c_A$ and $c_B-$uniformly disconnected sets, respectively, where $c_A\ge c_B \ge1$ and $n, m \ge 1$. Then $A \times B \subset \R^{n+m}$ is uniformly disconnected. 
\end{lemma}
\begin{proof}
Let $0<r<\diam{A \times B}$ and take \[c = \frac{\diam{A \times B}}{\min (\diam{A},\diam{B})}.\] Consequently, $r/c <  
\min (\diam{A},\diam{B})$. Consider an arbitrary point $\alpha = (a,b) \in A \times B$. By our assumptions, there exists sets $E_A \subset A$ containing $a$, and $E_B \subset B$ containing $b$, such that 
\begin{align*}
\dist{E_A, A \setminus E_A} &\ge \frac{r}{c c_A}\\
\dist{E_B, B \setminus E_B} &\ge \frac{r}{c c_B}, 
\end{align*} where $\diam{E_A} \le r/c$ and $\diam{E_B} \le r/c$.
Consider the set $E_A \times E_B$, which must contain $\alpha$. Finally, we conclude that \[\dist{E_A \times E_B, (A \times B) \setminus (E_A \times E_B)} \ge \min(\frac{r}{c c_B},\frac{r}{c c_A}) = \frac{r}{c c_A}.\qedhere\] 
\end{proof}

Now we justify directly why the Cantor set $E \subset \R$ is uniformly perfect and uniformly disconnected. 

\begin{proposition}
Let $E \subset \R$ be the Cantor set constructed in Lemma \ref{cantor_set_theorem}. The set $E$ is uniformly perfect and uniformly disconnected. 
\end{proposition}
\begin{proof}
We deal with uniform perfectness first. Recall that \[E = \bigcap_{i=1}^{\infty} E_i\] where each $E_i$ is a disjoint union of closed intervals of length $a_i(1+2\delta)$.

Let $x \in E$ and $0<R<1$. At each stage of the construction, we are only ever reducing the lengths of the closed intervals by a fixed amount. In other words, for every $k \in \N$, $a_{k+1} = r a_k$ or $s a_k$. We can find an $N$ large enough such that \[a_{N+1} < R \le a_N.\] Of course, $x \in E_{N+1}$ and moreover $x$ lies in a unique closed interval which we call $I^{N+1}$ of length $a_{N+1}(1+2\delta)$. Now, wherever $x$ lies in this interval, we know that there exists a point $y \in E \cap I^{N+1}$ such that $|x-y| \ge a_{N+1}/2$. Moreover, we can conclude that \[R>a_{N+1}\ge|x-y|\ge \frac {a_{N+1}}{2} \ge \frac{r a_N}{2} \ge \frac{rR}{2}.\] Therefore, the compact set $E$ is $2/r-$uniformly perfect.

We prove uniform disconnectedness of $E$ now. Choose $\epsilon < 1-2s$. Let $x$ and $y$ be two distinct points in $E$. We can always find a large enough $N$ such that $a_{N+1} < |y-x| \le a_N$. Recall that in the construction of $E$, each closed interval in $E_k$ splits into two `daughter' closed intervals. Any two points of $E$ lying on each daughter interval must be separated, at least, by a gap of length $(a_k - 2a_{k+1}) \ge a_k(1-2s)$, since $r<s<1/2$. As $a_{N+1} < |y-x|$ we know that a chain of points of $E$ between $x$ and $y$ must contain two points separated by a length of at least $a_N(1-2s)$. And we know that $\epsilon|y-x| < a_N(1-2s)$. We can conclude then that we cannot find any $\epsilon-$chain between distinct points of $E$, so it is uniformly disconnected. 
\end{proof}

\section*{Acknowledgements}
The authors would like to thank Christopher Bishop for presenting a talk at the Open University in the Autumn of 2024 which inspired us to begin thinking about packing and Hausdorff dimension of Julia sets. Christopher's talk was part of a Holomorphic Dynamics meeting supported by a London Mathematical Society Scheme 3 grant.

\printbibliography
\end{document}